\documentclass[12pt,a4paper]{amsart}
\usepackage[T1]{fontenc}
\usepackage{lmodern}
\usepackage{amsmath,amssymb,amsthm}
\usepackage{booktabs,microtype}
\usepackage[unicode,hidelinks]{hyperref}
\hypersetup{
  pdftitle={Products of seven consecutive integers equal to products of two or four consecutive integers},
  pdfauthor={Ákos Pintér},
  pdfsubject={Integral points on a genus-three curve},
  pdfkeywords={consecutive integers, hyperelliptic curves, integral points, Mordell-Weil sieve},
  bookmarksnumbered=true
}
\newcommand{\doi}[1]{\unskip~\mbox{\href{https://doi.org/#1}{doi:\nolinkurl{#1}}}}
\newtheorem{theorem}{Theorem}[section]
\newtheorem{proposition}[theorem]{Proposition}
\newtheorem{lemma}[theorem]{Lemma}
\newtheorem{corollary}[theorem]{Corollary}
\newcommand{\Q}{\mathbb Q}
\newcommand{\Z}{\mathbb Z}

\newcommand{\F}{\mathbb F}
\newcommand{\hh}{\widehat h}

\title[Equal products of consecutive integers]{Products of seven consecutive integers equal to products of two or four consecutive integers}
\author[\'A. Pint\'er]{\'Akos Pint\'er}
\address{Institute of Mathematics, University of Debrecen, Debrecen, Hungary}
\email{\href{mailto:apinter@science.unideb.hu}{apinter@science.unideb.hu}}

\urladdr{\href{https://orcid.org/0000-0002-4586-182X}{0000-0002-4586-182X}}
\subjclass[2020]{Primary 11D41, Secondary 11G30, 11Y50}
\keywords{Products of consecutive integers, hyperelliptic curves, integral points,
Abelian logarithms, Mordell--Weil sieve}
\date{}

\begin{document}
\baselineskip=17pt

\begin{abstract}
\normalsize\baselineskip=17pt
MacLeod and Barrodale conjectured that a product of two consecutive
positive integers cannot be a product of four or more consecutive
positive integers. We prove their conjecture for seven factors.
For products of seven and four consecutive positive integers, we
prove that the two pairs of initial factors recorded by MacLeod
and Barrodale, $(1,7)$ and $(8,63)$, are the only solutions. We determine all affine
integral points on the two associated genus-three curves. Both
Jacobians have rank seven. In each case three real Abelian
logarithms reduce the search to coefficient vectors of Euclidean norm at most $21$. The same divisor identity accounts for the
two nonintegral points left by each sieve.
\end{abstract}
\maketitle
\baselineskip=17pt

\section{Introduction}

In the last table of their paper on equal products of consecutive
integers, MacLeod and Barrodale \cite[p.~259]{mb} recorded the
identities
\begin{align*}
 1\cdot2\cdot3\cdot4\cdot5\cdot6\cdot7&=7\cdot8\cdot9\cdot10,\\
 8\cdot9\cdot10\cdot11\cdot12\cdot13\cdot14&=63\cdot64\cdot65\cdot66.
\end{align*}
Immediately after the table they conjectured that a product of
two consecutive positive integers is never a product of four or
more consecutive positive integers. We settle the case of seven
factors and prove that the two identities above exhaust the
possibilities for seven and four factors.

Write $P_k(x)=\prod_{j=0}^{k-1}(x+j)$.
\begin{theorem}\label{thm:products}
For $x,y$ positive integers the equation $P_7(x)=P_2(y)$ has
no solution. The equation $P_7(x)=P_4(y)$ has precisely the two
solutions $(x,y)=(1,7)$ and $(8,63)$.
\end{theorem}

Mordell \cite{mordell}, Boyd and Kisilevsky \cite{bk}, and Hajdu and
Pint\'er \cite[Theorem~1(a)]{hp} solved the cases $(3,2)$, $(4,3)$
and $(6,4)$, respectively. Saradha, Shorey and Tijdeman
\cite[Theorem~1]{sst} gave effective bounds for equal products
along arithmetic progressions when one length is two or four,
the other is odd, and the lengths and common differences are fixed.
See also Hajdu and Tijdeman \cite[Section~2.3]{ht}.
For five factors, \cite{five} gives no positive solution against
two factors and only $(1,2)$ against four.

The earlier preprint \cite{seven} treated the second equation of
Theorem~\ref{thm:products}. The present paper incorporates that
result and gives a common proof for the two equations. The
additional case requires a different seventh generator and a
different local height estimate at $2$.

Put $t=x+3$ and
\[
 R(T)=T(T^2-1)(T^2-4)(T^2-9),\qquad f_c(T)=1+cR(T).
\]
Since $4P_2(y)+1=(2y+1)^2$ and $P_4(y)+1=(y^2+3y+1)^2$, we
are led to the curves
\begin{equation}\label{eq:curves}
 C_c:\quad z^2=f_c(t),\qquad
 \begin{cases}
 c=4,\ z=2y+1 &\text{for two factors},\\
 c=1,\ z=y^2+3y+1 &\text{for four factors}.
 \end{cases}
\end{equation}
The subscript on $C_c$ denotes the multiplier of $R$.
For $c=1$ the additional condition on $z$ is that $4z+5$ be a
square. We prove the following stronger result.

\begin{theorem}\label{thm:curve}
Let $\mathcal T=\{(j,\pm1):j\in\Z,\ -3\le j\le3\}$.
The complete sets of affine integral points are
\[
 \begin{aligned}
 C_4(\Z)&=\mathcal T,\\
 C_1(\Z)&=\mathcal T\cup\{(4,\pm71),(11,\pm4159)\}.
 \end{aligned}
\]
\end{theorem}

Each $f_c$ has one root within $1/8$ of each of the integers
$-3,\ldots,3$, by its signs at the ends of these intervals.
The smooth projective model has genus three and one point
$\infty$ at infinity. Let $J_c$ be its Jacobian and write
$D(t,z)=[(t,z)-\infty]$. We suppress $c$ in $J_c$ and $f_c$
when working on either curve separately. All logarithms are
natural unless a base is specified.

For both curves the rank of $J(\Q)$ is seven. We first exhibit a
basis and bound the height pairing from below. The effective
estimate of Bugeaud, Mignotte, Siksek, Stoll and Tengely
\cite[Theorem~9.2]{bmsst} then bounds the coefficients of $D(t,z)$.
As in the genus-two calculations of Gallegos-Ruiz \cite{gr},
integration from infinity leads to simultaneous approximations.
Here there are three linear forms in seven integers. Three lattice
reductions give the same coefficient bound on both curves.
We finish by a Mordell--Weil sieve and identify every surviving
class by a principal divisor.

\section{The rank and the descent images}\label{sec:rank}
On either curve put $G_i=D(i-4,1)$ for $1\le i\le6$. For the
seventh class take
\[
 G_7=\begin{cases}
 [(1+\mathrm i,11+20\mathrm i)+(1-\mathrm i,11-20\mathrm i)-2\infty]
    & (c=4),\\
 D(4,71)& (c=1).
 \end{cases}
\]
Here $\mathrm i^2=-1$. For $c=4$ the class $G_7$ has Mumford
pair $(T^2-2T+2,20T-9)$.
\begin{proposition}\label{prop:rank}
For $c=4,1$ the group $J_c(\Q)$ is torsion-free of rank seven.
The subgroup $\Gamma=\sum_{i=1}^7\Z G_i$ has odd finite index.
\end{proposition}
\begin{proof}
Write $\theta$ for a root of $f_c$ and $K=\Q(\theta)$.
We use the monic integral model
\[
 X=ct,\qquad Y=c^3z,\qquad Y^2=F_c(X)=c^6 f_c(X/c).
\]
Put $\alpha=c\theta$. The polynomial $f_1$ is irreducible
modulo $2$. The Newton polygon of $f_4$ at $2$ has one side of
slope $2/7$, so $f_4$ is irreducible over $\Q_2$.
Put
\[
 d_4=826603\cdot3066507802331,\qquad
 d_1=17\cdot3457\cdot15601\cdot669577 .
\]
Both products are squarefree. The relevant field data are
\[
\begin{array}{c|cccr}
 c&\operatorname{disc}(F_c)&D_K&(e_2,f_2)&\operatorname{Cl}(K)\\ \hline
 4&2^{72}d_4&2^6d_4&(7,1)&\Z/732\Z\\
 1&d_1&d_1&(1,7)&\Z/12\Z\times\Z/2\Z
\end{array}
\]
There is a single prime above $2$ in either field. For the class
groups we used PARI/GP 2.17.2 with $B=\texttt{bnfinit}(P,1)$.
For $c=1$ take $P=f_1$. For $c=4$ the smaller defining polynomial
of $2\theta$ is
\[
 P(T)=T^7-56T^5+784T^3-2304T+32.
\]
In each case \texttt{bnfcertify}$(B)$ returned $1$. Thus neither
calculation depends on the generalized Riemann hypothesis.

By \cite[Lemma~4.1 and Proposition~4.6]{descent}, the
$X-\alpha$ map embeds $J(\Q)/2J(\Q)$ into the square classes
in $K$ with square norm and even valuations at the primes above
every odd prime. Indeed, the odd part of $\operatorname{disc}(F_c)$
is squarefree. The norm condition gives even valuation at the
unique dyadic prime as its residue degree is odd.

Let $V$ be the space of square classes with all finite valuations
even. Sending $[a]$ to the ideal class of $\mathcal A$, where
$(a)=\mathcal A^2$, gives an exact sequence
\[
 1\longrightarrow\mathcal O_K^\times/\mathcal O_K^{\times2}
 \longrightarrow V\longrightarrow\operatorname{Cl}(K)[2]
 \longrightarrow 1.
\]
The unit term has dimension seven since $K$ is totally real.
The norm of a representative of a class in $V$ is a square up to
sign, and $N_{K/\Q}(-1)=-1$. Imposing square norm leaves
dimension seven for $c=4$ and eight for $c=1$.

For $c=1$ one more condition comes from the real place. Order
the roots as $\theta_1<\cdots<\theta_7$. Every descent image has
equal signs at $\theta_2$ and $\theta_3$. Indeed, take a rational
divisor representing the given class, possible since $\infty$ is
rational. Any contribution from the finite branch points is a
multiple of their full orbit and may be removed using the divisor
of $z$. No real point has abscissa in $(\theta_2,\theta_3)$, where
$f_1<0$, and conjugate nonreal points contribute positive factors.
The sign condition is independent of the preceding ones. In fact,
for $H(T)=T^3-T^2-4T+3$ we have
\[
 N_{K/\Q}(H(\theta))=47^2,\qquad
 (H(\theta))=(47,\theta-17)^2 .
\]
The latter equality follows from the norm and
$\gcd(f_1,H)=T-17$ modulo $47$. But
$\theta_2\in(-2,-199/100)$, $\theta_3\in(-3/2,-1)$, and
$H(\theta_2)<0<H(\theta_3)$. This proves the upper bound seven
in both cases.

For the lower bound the first six descent images are represented
by $j-\theta$, $-3\le j\le2$. The last is represented by
$\theta^2-2\theta+2$ for $c=4$ and $4-\theta$ for $c=1$.
Scaling by $c$ in the monic model does not affect square classes.
At each of the following pairs $(p,r)$ reduce $\theta$ to the
simple root $r$ of $f_c$ modulo $p$.
\[
\begin{array}{c|l}
 c&(p,r)\\ \hline
 4&(17,12),(19,15),(37,9),(43,24),(47,25),(53,13),(53,48)\\
 1&(13,6),(23,15),(23,18),(29,10),(37,14),(37,27),(41,14)
\end{array}
\]
All representatives are units. Recording squares as zero and
nonsquares as one gives two matrices of rank seven over $\F_2$.
For either curve the group orders at the good primes $3$ and $7$
are $86$ and $911$, respectively. Since $\gcd(3\cdot86,7\cdot911)=1$,
injectivity of reduction on prime-to-characteristic torsion excludes
all rational torsion. This proves the proposition.
\end{proof}

\section{Heights and saturation}\label{sec:height}

Use the original models $z^2=f_c(t)$ throughout this section.
For $P\in J(\Q)$ let $\xi=(\xi_1,\ldots,\xi_8)$ be primitive
integral Kummer coordinates in the normalization of \cite{stoll}.
Write $H_K(P)=\|\xi\|_\infty$, $h_K=\log H_K$ and
$\hh(P)=\lim_{k\to\infty}4^{-k}h_K(2^k P)$. This is the canonical
height for $2\Theta$.

\begin{lemma}\label{lem:local}
For every $P\in J_c(\Q)$ we have
\begin{equation}\label{eq:compare}
 h_K(P)-a_c<\hh(P)<h_K(P)+b_c,
 \quad
 \begin{array}{c|rrr}
 c&a_c&b_c&M_c\\ \hline
 4&5&13&32\\
 1&2.54&10&4
 \end{array}
\end{equation}
More precisely, for $1\le j\le8$,
\begin{equation}\label{eq:coordinates}
 |\xi_j|\le M_c\exp(\hh(P))\,3.16^{1/4^9}\,u_{c,j},
\end{equation}
where the entries of $10^5 u_c$ are
\[
\begin{array}{c|rrrrrrrr}
 c=4&282&2460&5950&6760&13130&14750&35660&315100\\
 c=1&4520&9870&23860&27080&52750&59250&143000&315960 .
\end{array}
\]
\end{lemma}

\begin{proof}
Use Stoll's quartic duplication map $\delta$ and put
\[
 \varepsilon_v(P)=\log\|\delta(\xi)\|_v-4\log\|\xi\|_v,\qquad
 \mu_v(P)=\sum_{k\ge0}4^{-k-1}\varepsilon_v(2^kP),
\]
where the norms are maximum norms. Then
$\hh=h_K+\sum_v\mu_v$ by telescoping.

\smallskip\noindent
\emph{Finite places.}
The discriminant of the binary octic $Z^8 f_c(X/Z)$ is
$2^{16}d_4$ for $c=4$ and $d_1$ for $c=1$. At an odd prime the
root at infinity is simple and the discriminant valuation is at
most one. Hence $\mu_p=0$ by \cite[Lemmas 10.1 and 10.7]{stoll}.
For $c=1$ the first of these lemmas also gives
$-2\log2\le\mu_2\le0$.

Let $\theta_1<\cdots<\theta_7$ be the roots of $f$. Index the
35 nonzero even two-torsion points by triples $a\subset\{1,\ldots,7\}$,
using the partition with first part $a\cup\{\infty\}$.
For the binary quartics $Z\prod_{i\in a}(X-\theta_i Z)$ and
$c\prod_{i\notin a}(X-\theta_i Z)$ the resultant is
\[
 r_a=c^4\prod_{i\in a,\ j\notin a}(\theta_i-\theta_j).
\]
For $c=4$ choose $q$ with $q^7=4$. The polynomial $f_4(X/q)$
is integral at $2$ with separable reduction $X^7+1$. Thus each
difference of distinct roots of $f_4$ has valuation $-2/7$,
where $v_2(2)=1$. This gives $v_2(r_a)=8-24/7=32/7$.
As in \cite[Example 10.2]{stoll}, Lemma~10.1 of that paper gives
$\varepsilon_2\ge -(6+64/7)\log2$. Since $\varepsilon_2$ is an
integral multiple of $\log 2$, we have $-5\log2\le\mu_2\le0$.
In both cases $-\mu_2\le\log M_c$.

\smallskip\noindent
\emph{Real place.}
We give details of both inequalities to specify the constants
independently of any floating-point height algorithm.
For a reduced Mumford pair $(A(T),B(T))$ with $\deg A=3$, $A$ monic,
write $D_0(T)=(B(T)^2-f(T))/A(T)$ and use subscripts for coefficients
in ascending order, with missing coefficients zero. Put
$\eta_{ij}=2B_i B_j-A_i (D_0)_j-A_j (D_0)_i$. The coordinates in
\cite[\S2]{stoll} are
\[
 \begin{aligned}
 (\xi_1,\ldots,\xi_7)&=(1,\eta_{24},\eta_{14},\eta_{04},
              \eta_{04}+\eta_{13},\eta_{03},\eta_{02}),\\
 \xi_8&=\xi_2\xi_7-\xi_3\xi_6+\xi_4\xi_5 .
 \end{aligned}
\]
Here the coordinates are normalized by $\xi_1=1$ before clearing
denominators. With $A(T)=\prod_{i\in a}(T-\theta_i)$ and $B(T)=0$
this gives the vector $\tau_a$ of the corresponding torsion point.

Let $S$ be the antidiagonal matrix with entries
$(1,-1,1,-1,-1,1,-1,1)$. Write $y_a$ for Stoll's quadrics
normalized by $y_a(e_8)=1$, where $e_8$ represents the origin.
By \cite[\S\S5--7, in particular Lemma 6.4 and Theorem 7.3]{stoll},
\begin{equation}\label{eq:interp}
 y_a(\tau_b)=r_b C_{ba},\qquad C_{ba}=(-1)^{1+|a\cap b|},\qquad
 y_a(\xi)^2=\tau_a^{\mathsf T} S\delta(\xi).
\end{equation}
Indeed, for the translation matrices $M_a$ one has
$\tau_b=M_be_8$, $M_b^{\mathsf T}SM_b=r_b S$,
$M_aM_b=C_{ba}M_bM_a$ and $y_a(\xi)=\xi^{\mathsf T}SM_a\xi$.
The sign counts the common branch points, including infinity.

The space of quadratic forms restricted to the Kummer variety has
dimension 35, the only relation being
$\xi_1\xi_8-\xi_2\xi_7+\xi_3\xi_6-\xi_4\xi_5=0$.
The matrix $C$ is invertible by rational elimination. Thus the
$y_a$ form a basis, and evaluation at the $\tau_b$ gives
\[
 \xi_j^2=\sum_a V_{aj}y_a(\xi),\qquad
 V_{\cdot j}=C^{-1}(\tau_{b,j}^2/r_b)_b.
\]
Set $b_{0,j}=1$ and iterate
\[
 b_{k+1,j}=\left(\sum_a |V_{aj}|
   \left(\sum_{i=1}^8|\tau_{a,i}|\,b_{k,9-i}\right)^{1/2}\right)^{1/2}.
\]
It follows from \eqref{eq:interp} that
$|\xi_j|\le b_{k,j}\|\delta^k(\xi)\|_\infty^{1/4^k}$.
Nine iterations give $b_{9,j}<u_{c,j}$ in both cases.
By \cite[Lemma 10.5]{stoll},
\[
 -\mu_\infty(P)\le\frac{4^9}{4^9-1}\log\|b_9\|_\infty<\log 3.16 .
\]
This proves the lower inequality in \eqref{eq:compare} since
$\log(3.16M_c)<a_c$. For primitive integral $\xi$, telescoping gives
\[
 4^{-9}\log\|\delta^9(\xi)\|_\infty
 =\hh(P)-\sum_{p<\infty}\mu_p(P)-4^{-9}\mu_\infty(2^9P).
\]
This proves \eqref{eq:coordinates}.

For the other direction, omit the monomial $\xi_1\xi_8$ and
interpolate the $y_a$ in the remaining 35 quadratic monomials
using \eqref{eq:interp}. The maximum sum of absolute coefficients
is bounded by $B_4=35\,500\,000$ and $B_1=269\,000$, respectively.
In lexicographic order on the triples, take rows $1,2,3,4,6,7,10,16$
of the matrix with rows $\tau_a^{\mathsf T}$. In both cases the
inverse of this square submatrix has maximum absolute row sum less
than $29$. Multiplication by $S$ preserves the maximum norm, so
\[
 \|\delta(\xi)\|_\infty\le 29 B_c^2\,\|\xi\|_\infty^4.
\]
To check these bounds and the nine iterations, we isolate each root
by sign changes and bisection and round outwards on a grid of mesh
$10^{-55}$ after every arithmetic operation. Every interval used
as a divisor excludes zero. Summing the geometric series gives
$\mu_\infty\le\frac13\log(29B_c^2)<b_c$.
\end{proof}

\begin{lemma}\label{lem:min}
For $P\in J_c(\Q)$ nonzero we have $\hh(P)>\lambda_c$, where
$\lambda_4=17/10$ and $\lambda_1=13/10$.
\end{lemma}
\begin{proof}
Suppose $\hh(P)\le\lambda_c$. The factor multiplying $u_{c,j}$ in
\eqref{eq:coordinates} is less than $176$ for $c=4$ and less than
$15$ for $c=1$. Thus $\xi_1=0$ and $P$ lies on $\Theta$.
The reduced degree is one or two, and
\[
\begin{array}{c|rrr}
 c&|\xi_2|&|\xi_5|&|\xi_7|\\ \hline
 4&\le4&\le23&\le62\\
 1&\le1&\le7&\le21
\end{array}
\]
In degree one the coordinates of $D(t,z)$ are
\begin{equation}\label{eq:single}
 (0:0:0:0:1:-t:t^2:-ct^3).
\end{equation}
Indeed, divide the two-point formula in \cite[\S2]{stoll} by
the square of the second abscissa and let that point tend to
infinity. If $t=m/n$ is in lowest terms with $n>0$, then
$n^2\mid\xi_5$ and $m^2\le|\xi_7|$.

In degree two write the first Mumford polynomial as $T^2+bT+d$.
The coordinates $\xi_2,\ldots,\xi_7$ are proportional to
$(1,b,d,b^2-d,bd,d^2)$, with $\xi_2\ne0$. Thus $\xi_2 b^2$
and $\xi_2 d^2$ are integers. The squares of the reduced
denominators divide $|\xi_2|$. Also
$d^2\le|\xi_7|$ and $b^2\le|\xi_5|+|d|$. Hence the following
ranges suffice.
\[
 \begin{array}{c|cc|ccc}
 c&|m|&n&(b,d)&|b|&|d|\\ \hline
 4&\le8&\le4&(\tfrac12\Z)^2&\le6&\le8\\
 1&\le4&\le2&\Z^2&\le4&\le4
 \end{array}
\]
To find the second polynomial $uT+v$, let $rT+s$ be the
remainder of $f$ modulo $T^2+bT+d$. For $u=0$ we need $r=0$
and $v^2=s$. Otherwise $w=u^2$ satisfies
\[
 (b^2-4d)w^2+(2br-4s)w+r^2=0,\qquad v=(r+bw)/(2u).
\]
This also treats a repeated root of the support polynomial,
since the equation in $w$ then has degree at most one.
It cannot vanish identically, as $f$ is irreducible.

The following table gives the numbers of reduced Mumford pairs,
including both signs, and the respective minima of
$\lfloor\log_2 H_K(16P)\rfloor$.
\[
 \begin{array}{c|rr|rr}
 &\multicolumn{2}{c|}{\text{Degree one}}&
  \multicolumn{2}{c}{\text{Degree two}}\\
 c&\text{Pairs}&\text{Minimum}&\text{Pairs}&\text{Minimum}\\ \hline
 4&14&666&92&1180\\
 1&16&495&82&831
 \end{array}
\]
Each $16P$ has reduced degree three. Its height is computed by
Cantor addition and the coordinate formula in Lemma~\ref{lem:local}.
Hence
\[
 \hh(P)>\frac{666\log2-5}{256}>\frac{17}{10},\qquad
 \hh(P)>\frac{495\log2-2.54}{256}>\frac{13}{10},
\]
for $c=4$ and $c=1$, respectively, a contradiction.
\end{proof}

\begin{proposition}\label{prop:basis}
The classes $G_1,\ldots,G_7$ form a basis of $J(\Q)$. For every
integral point $(t,z)$ with $t\ge 4$, the unique vector
$n\in\Z^7$ with $D(t,z)=\sum n_i G_i$ satisfies
\begin{equation}\label{eq:norm}
 \frac7{20}\|n\|_2^2\le\hh(D(t,z))<3\log t+15 .
\end{equation}
\end{proposition}
\begin{proof}
Let $H$ be the Gram matrix for the height on the given generators,
so $\hh(\sum n_iG_i)=n^{\mathsf T}Hn$. For $P=G_i$ and
$P=G_i+G_j$ with $i<j$, compute $k=\lfloor\log_2 H_K(32P)\rfloor$.
By \eqref{eq:compare} we have
\[
 \frac{0.693147k-a_c}{1024}<\hh(P)<
 \frac{0.693148(k+1)+b_c}{1024}.
\]
Polarize these intervals using
$2H_{ij}=\hh(G_i+G_j)-\hh(G_i)-\hh(G_j)$. Let $M$ be the matrix
of midpoints and $e$ the largest row sum of the radii. The
successive leading principal minors of $M-(e+7/20)I$, multiplied
by $1000$ and rounded down, are
\[
\begin{array}{c|rrrrrrr}
 c=4&2855&5586&8163&9683&9587&2657&3793\\
 c=1&2360&3587&3612&2853&1739&39&59
\end{array}
\]
Here $e=93500273/1024000000$ and $264773479/4096000000$,
respectively. Since $H-M$ is symmetric with operator norm at
most $e$, we obtain
\[
 H\succeq(7/20)I,\qquad
 \det H\le\det(M+eI)<\begin{cases}262&(c=4),\\41&(c=1).\end{cases}
\]
Let $I_\Gamma=[J(\Q):\Gamma]$. The determinant of the full
height lattice is $\det H/I_\Gamma^2$. The classical value
$\gamma_7^7=64$ of the Hermite constant and Lemma~\ref{lem:min}
give
\[
 I_\Gamma^2<64\det H/\lambda_c^7<21^2.
\]
The index is odd by Proposition~\ref{prop:rank}.

For each odd prime $\ell\le19$ use the following seven good
reduction primes for each curve.
\[
\setlength{\arraycolsep}{3pt}\begin{array}{@{}r|l|l@{}}
 \ell&c=4&c=1\\ \hline
 3&71,89,107,131,263,269,331&41,47,67,97,103,109,157\\
 5&79,103,149,157,191,233,263&41,59,331,353,467,641,733\\
 7&67,89,103,131,139,263,419&83,127,251,353,401,593,751\\
11&233,307,383,641,673,709,727&229,347,353,401,421,443,457\\
13&107,191,227,271,421,439,509&101,103,149,223,307,347,421\\
17&157,467,883,991,1181,1259,1409&443,653,1097,1471,1559,2017,2027\\
19&37,151,173,683,787,983,991&67,751,1471,1597,1933,2383,2447
\end{array}
\]
For each listed $p$ some $\overline G_i$ has order $m$ divisible
by $\ell$, with $(1+\sqrt p)^6<2m$. To verify the order it suffices
to test $m\overline G_i=0$ and $(m/q)\overline G_i\ne0$ for every
prime $q\mid m$. By the Weil bound, $J(\F_p)$ is cyclic of order
$m$. Expressing each $(m/\ell)\overline G_j$ as a multiple of
$(m/\ell)\overline G_i$ gives a row over $\F_\ell$.
For each $\ell$ the seven rows have rank seven. If
$\sum n_jG_j\in\ell J(\Q)$, reduction and multiplication by
$m/\ell$ therefore give $n_j\equiv0\pmod\ell$ for all $j$.
This excludes every possible prime divisor of $I_\Gamma$.

Finally \eqref{eq:single} gives $h_K(D(t,z))=\log(ct^3)$ for
integral $t\ge4$. Since $\log c+b_c<15$, we obtain
\eqref{eq:norm}.
\end{proof}

\section{An absolute bound for the abscissa}\label{sec:baker}
\begin{proposition}\label{prop:baker}
For $c=1$ and $c=4$, every integral point $(t,z)$ with $t\ge4$
satisfies $\log t<10^{2391}$.
\end{proposition}
\begin{proof}
Put $X=ct$ and $Y=c^3z$. We apply \cite[Theorem~9.2]{bmsst}
to the monic model $Y^2=F_c(X)$ of Section~\ref{sec:rank}.
Write $\alpha=c\theta$ for a root of $F_c$ and $K=\mathbb Q(\alpha)$.
The signs of $F_c$ at $cj\pm c/4$ are opposite for each integer
$-3\le j\le3$. Thus all roots are real, of absolute value less
than $13$, and smaller than $X$. In particular $h(\alpha)<3$,
where $h$ denotes the absolute logarithmic Weil height.

Since the seven classes above span the Jacobian modulo doubling,
we have $X-\alpha=\kappa\xi^2$ for some $\xi\in K^\times$,
where $\kappa$ is a product of a subset of the six elements
$cj-\alpha$ for $-3\le j\le2$ and the element
\[
 \begin{cases}
 4-\alpha & (c=1),\\
 \alpha^2-8\alpha+32 & (c=4).
 \end{cases}
\]
Indeed the last factor comes from $(4,71)$ in the first case
and from the pair with $t=1\pm\mathrm i$ in the second. Scaling the
linear and quadratic representatives by $c$ and $c^2$ preserves
their square classes. Every conjugate of each linear factor has
absolute value less than $32$, and the corresponding bound for the
quadratic factor is $32^2$. Since $X$ exceeds all roots, the equality
$X-\alpha=\kappa\xi^2$ gives total positivity. Thus $\kappa$ is an
algebraic integer with $h(\kappa)\le8\log32<28$.

By the discriminants in Section~\ref{sec:rank}, at each odd
ramified prime the order $\mathbb Z[\alpha]$ is maximal and the
field discriminant has exponent one. Inertia acts on the roots
by a transposition, since the prime is tame and there is a single
ramified prime of index two and residue degree one. The Galois
group is transitive of prime degree, hence primitive. The graph
whose edges are the conjugates of the transposition is therefore
connected, so the group is $S_7$. At $2$ the field $K$ is
unramified for $c=1$. For $c=4$ the Newton polygon of $F_4$ at $2$
has the single slope $-12/7$, so $2$ is totally and tamely
ramified and inertia acts by a $7$-cycle.

For distinct roots put $E_{ij}=\mathbb Q(\alpha_i,\alpha_j)$.
Its $42$ embeddings correspond to ordered pairs of distinct roots.
At a tame prime the discriminant exponent is the degree minus
the number of inertia orbits on embeddings, by the formula
$\sum_{\mathcal P} f_{\mathcal P}(e_{\mathcal P}-1)$.
A transposition fixes $20$ pairs and exchanges the remaining $22$
in pairs. A $7$-cycle has six orbits. Thus
\[
 |D_{E_{ij}}|=
 \begin{cases}
 d_1^{11} & (c=1),\\
 2^{36}d_4^{11} & (c=4).
 \end{cases}
\]

The ideal $(X-\alpha)$ is a square in $K$. Indeed, at any prime $p$
dividing its norm $Y^2$ where $\mathbb Z[\alpha]$ is maximal,
only the degree-one prime $(p,\alpha-X)$ can occur. In the
remaining case $p=2$, $c=4$, there is again just one prime,
of residue degree one. Hence all valuations are even.
Writing $\kappa_i$ for the image of $\kappa$ under
$\alpha\mapsto\alpha_i$, we have
\[
 K_{ij}=E_{ij}(\sqrt{\kappa_i\kappa_j})
       =E_{ij}\bigl(\sqrt{(X-\alpha_i)(X-\alpha_j)}\bigr).
\]
The last radicand has even valuation at every finite prime of
$E_{ij}$, so locally we may replace it by a unit modulo squares.
The relative discriminant therefore divides $(4)$, by the
discriminant of $T^2-u$ for a local unit $u$. In particular
\[
 |D_{K_{ij}}|\le B=4^{42}(2^{36}d_4^{11})^2.
\]
These fields are totally real and have degree $d=42$ or $84$.
The compositum $L=K_{12}K_{13}$ is totally real of degree
$210$, $420$ or $840$.

Landau's regulator bound \cite[Lemma~5.1]{bmsst} at $s=6/5$ gives
\[
 R_{K_{ij}}^5<2^{5(1-d)} B^3\,3^{-d}
       (6/5)^{5(d+1)}5^{5(d-1)}.
\]
Here we used $\Gamma(3/5)\le\pi^{2/5}$ by logarithmic convexity
and $\pi>3$. We can therefore take $R=10^{303}$ for both degrees.
In the notation of \cite[Theorem~9.2]{bmsst}, the maximum unit
rank is $r\le83$ and
$\log N\le84(h(\kappa)+2h(\alpha)+\log 2)<3000$.
Using \cite[Lemmas~4.2, 6.1--6.3 and 7.1--7.2]{bmsst} gives
\[
\begin{gathered}
 c_1^*<10^{65},\qquad c_4^*<10^{233},\qquad c_5^*<10^{327},\\
 \partial_{L/L}<530000,\quad \partial_{L/K_{ij}}<28500,\quad
 C(L,2r+1)<10^{273}.
\end{gathered}
\]
Consequently $H^*<10^{631}$, $A_1^*<10^{2386}$ and
$A_2^*<550\cdot10^{2386}$. Since $\log(4\cdot10^{2386})<5500$,
\cite[Theorem~9.2]{bmsst} yields
\[
 \log t\le\log X<8(5500+550)10^{2386}+10^{631}
                  +20+13\cdot28+19\cdot3<10^{2391}.
\]
\end{proof}

\section{Real periods and the coefficient bound}\label{sec:real}

Combining Proposition~\ref{prop:baker} with \eqref{eq:norm} gives
$\|n\|_2<10^{1250}$. Our aim is the following common bound.

\begin{proposition}\label{prop:ball}
On either curve, if $(t,z)$ is integral and $t\ge12$, the vector
of $D(t,z)$ in the basis of Proposition~\ref{prop:basis} satisfies
$\|n\|_2<21$.
\end{proposition}

\subsection{The real periods}
Put $\omega=(1,u,u^2)^{\mathsf T}\,du/z$ and order the seven real
roots of $f$. Each bounded interval on which $f>0$ gives a real
oval. Take the three columns of $\Omega$ to be the integrals of
$\omega$ around these ovals, going from left to right on the
positive sheet and returning on the negative sheet.

These columns generate the full lattice of real periods. Indeed,
the six lifts of the intervals between successive finite roots,
traversed on both sheets, have alternating intersection matrix with
neighbouring entries $\pm1$ and all other entries zero. Its
determinant is one, so these cycles form an integral homology
basis. The other three periods are purely imaginary, and their
imaginary parts are linearly independent. Up to orientation,
these parts are integrals of $(1,u,u^2)^{\mathsf T}$ with respect
to positive measures on three disjoint intervals in increasing
order. Multilinearity expresses the determinant as the integral
of the positive product
$(u_2-u_1)(u_3-u_1)(u_3-u_2)$.

Let $L_i$ be a real logarithm of $2G_i$. For $1\le i\le6$, put
$j=i-4$ and integrate twice from the nearest branch point to
$(j,1)$ on the positive sheet. This gives $L_i$ because the class
of the branch point relative to infinity has order two.
For $G_7$ the two curves
require different paths. On $C_1$ take
$L_7=-2\int_4^\infty\omega$ on the positive sheet. On $C_4$ put
\[
 V=\int_1^{1+\mathrm i}\omega,\qquad
 L_7=2L_5+4\operatorname{Re} V .
\]
The path is the vertical segment starting at $(1,1)$. For
$0<v\le1$,
\[
 \operatorname{Im} f(1+\mathrm i v)
   =4v(48+56v^2+7v^4-v^6)>0.
\]
Consequently the lift ends at $(1+\mathrm i,11+20\mathrm i)$.
Adding the conjugate path and doubling gives the stated logarithm.
Define
\[
 L=(L_1,\ldots,L_7),\qquad A=\Omega^{-1}L .
\]

\subsection{Integration paths}
For $j=-3,\ldots,2$ start at $(j,1)$, set $\sigma=(-1)^j$, and
integrate along the polygonal path with successive vertices
\[
 j+\mathrm i/8,\quad j+(\sigma+\mathrm i)/8,\quad j+\sigma/8.
\]
The real interval between $j$ and $j+\sigma/8$ contains just
one root and $f$ is negative at the far endpoint. Deforming the
path to the upper side of this interval shows that the real part
of the integral is $-L_{j+4}/2$. For $j=-3,-1,1$ also compute
$W_j=\int_j^{j+1}\omega$ on the positive sheet. The corresponding
oval period is $L_{j+4}-L_{j+5}+2W_j$.

The tenth path on $C_4$ is the segment defining $V$. On $C_1$
substitute $x=1/u$ in the integral from $4$ to infinity. With
$Q(x)=x^8 f_1(1/x)$ its component of index $k=0,1,2$ becomes
\[
 \int_0^{1/4}\frac{x^{2-k}\,dx}{\sqrt{Q(x)}}.
\]
All roots of $Q$ are real and the only one in $[-1/8,1/4]$ is
zero. Take the path from $1/4$ through $1/4+\mathrm i/8$ and
$(-1+\mathrm i)/8$ to $-1/8$. Let $I_j$ be the integral of
$x^j\sqrt{Q(1/4)/Q(x)}\,dx$ along this path with the square root
initially one. Since $\sqrt{Q(1/4)}=71/256$, the $k$th component
of $L_7$ is $(512/71)\operatorname{Re} I_{2-k}$. The sign comes
from reversing the interval and multiplying by $-2$.

\subsection{Error bounds}
Let $P$ denote the polynomial under the radical, of degree $d\le8$.
On a straight segment $u=a+hw$, $0\le w\le1$, write
\[
 P(a+hw)/P(a)=1+\sum_{j=1}^d q_j w^j .
\]
Use the submultiplicative norm $|x+\mathrm i y|_1=|x|+|y|$.
Bisect until $\sum_j2^j|q_j|_1\le1/2$. In the order just specified
the numbers of segments are
\[
\begin{array}{c|rrrrrrrrrr}
 c=4&65&51&44&44&44&52&74&50&56&54\\
 c=1&55&42&34&34&35&42&60&36&40&47 .
\end{array}
\]
On each segment $|a|_1\le4$ and $|h|_1\le1$.
The normalized inverse square root has constant term $b_0=1$
and coefficients given by
\[
 b_n=-\sum_{k=1}^{\min(d,n)}
       \left(1-\frac{k}{2n}\right)q_k b_{n-k}.
\]
The binomial expansion gives $\sum_n 2^n|b_n|_1\le\sqrt2$.
The recurrence has sum of coefficient norms at most $1/4$.

Set $B=15\,100$ and $U=2^B$. Rounding each real and imaginary
component down to a multiple of $1/U$ costs less than $2/U$
in the chosen norm, so each computed $b_n$ has error below $3/U$.
Truncation after $B+14$ terms beyond $b_0$ costs less than $1/U$.
The program may stop earlier if the last $d$ computed
coefficients all have norm at most $4/U$. The corresponding
exact norms are then at most $7/U$, and each successive block of
$d$ contracts by a factor of at least four. Thus the omitted
tail has norm less than $64/U$ in either case. For the normalized
endpoint multiplier $\sum b_n$ and each moment
$\sum b_n/(n+r)$, $1\le r\le3$, the total error is at most
\[
 \frac{5(B+15)+64}{U}<\delta=\frac{2^{17}}{U},
\]
including rounding in the divisions.

Both exact and computed normalized multipliers have norm less
than two. After $\ell$ segments the error in the accumulated
multiplier is at most $\ell 2^\ell(\delta+2/U)$ by induction,
hence less than $2^{98}/U$.
The three differentials use the moments multiplied by powers of
$h$ and the coefficients of $1,a+hw,(a+hw)^2$. The sum of the
coefficient norms for each polynomial is at most $25$.
Including the final products and roundings gives an error per
path component bounded by
\[
 74\cdot32\bigl(2\cdot2^{98}/U+2^{74}\delta+10/U\bigr)
     <2^{120}/U.
\]
The sum of the absolute multipliers in any assembled entry is at most eight. Every entry of the matrices $\widetilde\Omega$ and
$\widetilde L$ thus differs from its true value by less than
$\epsilon=2^{-14900}$.

\subsection{Three linear forms}
Set $\widetilde A=\widetilde\Omega^{-1}\widetilde L$. Exact
rational inversion gives the first two bounds in each row below.
The last follows from the Neumann series since
$\|\Omega-\widetilde\Omega\|_\infty\le3\epsilon$, where the
matrix norm is the maximum absolute row sum.
\[
 \begin{array}{c|ccc}
 c&\|\widetilde\Omega^{-1}\|_\infty&
       \max_{i,j}|\widetilde A_{ij}|&\|\Omega^{-1}\|_\infty\\ \hline
 4&<3.212&<0.58&<3.22\\
 1&<1.599&<0.74&<1.60
 \end{array}
\]
From
$\Omega(A-\widetilde A)=L-\widetilde L+
(\widetilde\Omega-\Omega)\widetilde A$ we obtain
\[
 \max_{i,j}|A_{ij}-\widetilde A_{ij}|
    <4\epsilon\|\Omega^{-1}\|_\infty<2^{-14500}.
\]
For $u\ge t\ge12$ we have $f_c(u)\ge c(1-14/144)u^7$.
On either sheet the maximum norm of the real logarithm of
$2D(t,z)$ obtained by integrating twice from infinity is at most
$4/\sqrt{c(1-14/144)t}$. Its difference from $Ln$ is a real
period. Hence for some $m\in\Z^3$,
\begin{equation}\label{eq:forms}
 \|An-m\|_\infty\le\frac{4\|\Omega^{-1}\|_\infty}
 {\sqrt{c(1-14/144)t}}<\frac{8}{\sqrt t}.
\end{equation}

\begin{proof}[Proof of Proposition~\ref{prop:ball}]
For $0\le s\le14\,500$ put $K=2^s$ and form the row lattice
$\Lambda_s$ of
\[
 \begin{pmatrix}
 I_7 & \lfloor K\widetilde A^{\mathsf T}\rfloor\\
 0 & K I_3
 \end{pmatrix}.
\]
Each rounded entry differs from its true scaled value by less
than two. Suppose $\|n\|_2<N$ and $t>(8K)^2$. The lattice vector
with coefficients $(n,-m)$ has first seven coordinates $n$ and
remaining coordinates bounded in absolute value by
$1+2\sqrt7\,N$. It is nonzero by injectivity of the Abel map,
and has Euclidean norm less than $10(N+1)$.

For each scale and each curve we give ten integer rows in the
supplement. They lie in $\Lambda_s$ and their determinant has
absolute value $K^3$. Thus they form a basis.
Let $\Delta_j$ be the Gram determinant of its first $j$ rows,
with $\Delta_0=1$. Exact integer arithmetic gives
$\Delta_j\ge L_s^2\Delta_{j-1}$ for every $j$ with $L_s$ as in
the table. By orthogonal projection at the last nonzero
coefficient of any integral combination, the norm of every
nonzero lattice vector is at least $L_s$.
\[
 \begin{array}{r|r|rr|r}
 s&N& L_s\ (c=4)& L_s\ (c=1)&\text{New bound}\\ \hline
 14\,500&10^{1250}&2^{4349}&2^{4349}&\|n\|_2<416\\
 42&416&5192&5568&\|n\|_2<25\\
 29&25&280&306&\|n\|_2<21
 \end{array}
\]
In each row $L_s>10(N+1)$, forcing $t\le(8K)^2$. The new bound
follows from
\[
 \frac7{20}\|n\|_2^2\le6(s+3)\log 2+15 .
\]
The last row completes the reduction.
\end{proof}

\section{The sieve and the surviving divisors}\label{sec:sieve}

\subsection{The finite search}
For each curve we apply the Mordell--Weil sieve
\cite{bs,bmsst} to the closed ball $\|n\|_2\le21$, with both signs.
At each prime in the table below the group $J_c(\F_p)$ is cyclic
of order $m_p$, generated by the indicated reduction $T_p$.
We check the order as in the saturation calculation. Define
$b_{p,i}$ by $\overline G_i=b_{p,i}T_p$, and put
\[
 S_p=\{s\bmod m_p:sT_p=D(t,z),\ (t,z)\in C_c(\F_p)
                   \text{ affine}\}.
\]
An integral point necessarily gives $b_p\cdot n\bmod m_p\in S_p$.
The sets $S_p$ are obtained by enumerating the affine points.
The last column counts the vectors left after each successive
congruence for the given curve.
\[
\begin{array}{c|rcrrr}
 c&p&T_p&m_p&\#S_p&\text{Vectors left}\\ \hline
 4&103&G_2&1\,075\,270&100&794\,482\\
  &107&G_1&1\,237\,041&108&78\\
  &79&G_1&475\,780&75&16\\ \hline
 1&103&G_1&1\,249\,443&116&794\,010\\
  &109&G_1&1\,406\,736&119&68\\
  &113&G_1&1\,491\,783&116&20
\end{array}
\]

Split $n=(v,w)$ into blocks of three and four coordinates. Store
each of the $38\,911$ triples of norm at most $21$ under its
contribution to the first congruence. For each of the $961\,721$
quadruples of norm at most $21$ and each $s\in S_{103}$ retrieve
all matching triples. Test the sum of the two squared norms
against $441$ and then apply the remaining two congruences.
Every vector in the ball occurs in this procedure if it passes
the first congruence. A second enumeration, storing the quadruples
instead, gives the same lists.

Let $e_i$ be the standard basis vectors in $\Z^7$, and put
\[
 \begin{aligned}
 u&=(1,1,1,1,1,1,0),\\
 v&=(-2,0,0,-1,-2,-2,0),\\
 w&=(-1,1,-1,-1,1,-1,-1).
 \end{aligned}
\]
Up to sign, the survivors are $e_1,\ldots,e_6,u,v$ for $C_4$.
For $C_1$ there are just two further vectors, $e_7$ and $w$.

\subsection{Identification of the classes}
Write $[n]=\sum_i n_i G_i$. The divisor of $z-1$ gives
$[u]=D(3,-1)$ on both curves. The following identity explains why
the same additional vector $v$ survives both sieves.

\begin{lemma}\label{lem:extra}
Put $A(T)=(T+3)(T-1)(T-2)$ and $h_c(T)=1-6cTA(T)$.
On each curve,
\[
 [v]=D\bigl(1/(36c),h_c(1/(36c))\bigr).
\]
\end{lemma}
\begin{proof}
The identity $(T+2)(T+1)(T-3)+12=A(T)$ gives
\[
 f_c(T)-h_c(T)^2=cT A(T)^2(1-36cT).
\]
The function $z-h_c(t)$ has a pole of order eight at infinity.
It vanishes twice at each of $(-3,1),(1,1),(2,1)$, once at
$(0,1)$ and once at the displayed point. Its divisor gives the
assertion.
\end{proof}

The two points for $[v]$ are
\[
 \left(\frac1{144},\frac{145151}{17915904}\right)
 \quad\text{and}\quad
 \left(\frac1{36},\frac{9071}{279936}\right),
\]
respectively. Neither abscissa is integral.

On $C_1$ the last class $[w]$ is also obtained by interpolation.
Put $g(T)=1+\frac14(T+3)(T+1)T(T-2)$. Then
\[
 f_1(T)-g(T)^2=-\frac1{16}(T-4)(T-11)\prod_{j=-3}^2(T-j).
\]
In increasing order of the roots, $g$ takes the values
$1,-1,1,1,-1,1,71,4159$. Taking the divisor of $z-g(t)$ gives
\[
 D(11,4159)=-G_1+G_2-G_3-G_4+G_5-G_6-G_7=[w].
\]

\begin{proof}[Proof of Theorem~\ref{thm:curve}]
The Abel map is injective, and changing the sign of a vector
changes the sign of the ordinate. By Proposition~\ref{prop:ball}
and the preceding list there is no integral point with $t\ge12$.
For $t\le-4$ both polynomials are negative, and for $-3\le t\le3$
both are one. Direct square tests at $4\le t\le11$ give no point
on $C_4$ and just $(4,\pm71),(11,\pm4159)$ on $C_1$.
\end{proof}

\begin{proof}[Proof of Theorem~\ref{thm:products}]
For $x,y>0$ we have $t\ge4$ and $z>0$ in \eqref{eq:curves}.
Theorem~\ref{thm:curve} excludes $C_4$. On $C_1$ the two values
of $4z+5$ are $17^2$ and $129^2$. Thus $x=t-3$ and
$y=(\sqrt{4z+5}-3)/2$ give exactly $(1,7)$ and $(8,63)$.
\end{proof}

\begin{corollary}
Put $Z_k=\{1-k,\ldots,0\}$. The complete integer solution sets
for $P_7(x)=P_2(y)$ and $P_7(x)=P_4(y)$ are, respectively,
\[
 Z_7\times Z_2,\qquad
 (Z_7\times Z_4)\cup\{(1,7),(1,-10),(8,63),(8,-66)\}.
\]
\end{corollary}
\begin{proof}
The Cartesian products account for common value zero. At $t=4,11$
on $C_1$ the negative choices of $z$ give $4z+5<0$. For the
positive choices the involution $y\mapsto-3-y$ gives the two
additional solutions.
\end{proof}

\section*{Computational supplement}
The programs, data and run log for both curves are available at
\begin{center}
\url{https://github.com/apinter1967/7-24}
\end{center}
Revision \texttt{b2845d5} contains the archive
\texttt{seven\_two\_four\_verification.zip} and its unpacked files.
The command \mbox{\texttt{python verify.py}} certifies both class groups,
recomputes the integrals and checks the remaining calculations.
The programs use PARI/GP and Python with NumPy and
gmpy2. Floating-point arithmetic guides the choice of lattice
bases. Membership, determinants and lower bounds on lengths are
checked over the integers. No network access is required after
installation.

\section*{Use of AI tools}
OpenAI GPT-6 assisted in
writing and testing the verification programs for both equations
and in drafting and editing the manuscript. The author used
ChatGPT~6 to polish the mathematical English. The author is
responsible for the mathematical content and the computations.


\begin{thebibliography}{99}
\setlength{\itemsep}{6pt plus 1pt minus 1pt}
\interlinepenalty=10000
\hyphenpenalty=10000
\rightskip=0pt plus 2.2em
\tolerance=3200
\emergencystretch=2em

\bibitem{bk}
D.~W.~Boyd and H.~H.~Kisilevsky,
\emph{The Diophantine equation \mbox{$u(u+1)(u+2)(u+3)=v(v+1)(v+2)$}},
Pacific J. Math. \textbf{40}~(1972), \mbox{23--32}.
\doi{10.2140/pjm.1972.40.23}

\bibitem{bs}
N.~Bruin and M.~Stoll,
\emph{The Mordell--Weil sieve: proving non-existence of rational points on curves},
LMS J. Comput. Math. \textbf{13}~(2010), \mbox{272--306}.
\doi{10.1112/S1461157009000187}

\bibitem{bmsst}
Y.~Bugeaud, M.~Mignotte, S.~Siksek, M.~Stoll and Sz.~Tengely,
\emph{Integral points on hyperelliptic curves},
Algebra Number Theory \textbf{2}~(2008), \mbox{859--885}.
\doi{10.2140/ant.2008.2.859}

\bibitem{gr}
H.~R.~Gallegos-Ruiz,
\emph{Computing integral points on genus~2 curves estimating hyperelliptic logarithms},
Acta Arith. \textbf{187}~(2019), \mbox{329--344}.
\doi{10.4064/aa170315-16-4}

\bibitem{hp}
L.~Hajdu and \'A.~Pint\'er,
\emph{Combinatorial Diophantine equations},
Publ. Math. Debrecen \textbf{56}~(2000), \mbox{391--403}.
\doi{10.5486/PMD.2000.2179}

\bibitem{ht}
L.~Hajdu and R.~Tijdeman,
\emph{The Diophantine equation $f(x)=g(y)$ for polynomials with simple rational roots},
J. Lond. Math. Soc. (2) \textbf{108}~(2023), \mbox{309--339}.
\doi{10.1112/jlms.12746}

\bibitem{mb}
R.~A.~MacLeod and I.~Barrodale,
\emph{On equal products of consecutive~integers},
Canad. Math. Bull. \textbf{13}~(1970), \mbox{255--259}.
\doi{10.4153/CMB-1970-052-8}

\bibitem{mordell}
L.~J.~Mordell,
\emph{On the integer solutions of \mbox{$y(y+1)=x(x+1)(x+2)$}},
Pacific J. Math. \textbf{13}~(1963), \mbox{1347--1351}.
\doi{10.2140/pjm.1963.13.1347}

\bibitem{five}
\'A.~Pint\'er,
\emph{Products of five consecutive integers equal to
products of two or four consecutive integers},
\mbox{\href{https://arxiv.org/abs/2612.14525}{arXiv:2612.14525}} (2026).
\doi{10.48550/arXiv.2612.14525}

\bibitem{seven}
\'A.~Pint\'er,
\emph{Equal products of seven and four consecutive integers},
\mbox{\href{https://arxiv.org/abs/2612.14536}{arXiv:2612.14536}} (2026).
\doi{10.48550/arXiv.2612.14536}

\bibitem{sst}
N.~Saradha, T.~N.~Shorey and R.~Tijdeman,
\emph{On arithmetic progressions with equal products},
Acta Arith. \textbf{68}~(1994), \mbox{89--100}.
\doi{10.4064/aa-68-1-89-100}

\bibitem{descent}
M.~Stoll,
\emph{Implementing 2-descent for Jacobians of hyperelliptic curves},
Acta Arith. \textbf{98}~(2001), \mbox{245--277}.
\doi{10.4064/aa98-3-4}

\bibitem{stoll}
M.~Stoll,
\emph{An explicit theory of heights for hyperelliptic
Jacobians of genus three},
in: G.~B\"ockle, W.~Decker and G.~Malle (eds.),
Algorithmic and Experimental Methods in Algebra, Geometry, and Number Theory,
Springer, Cham, 2017,~\mbox{665--715}.
\doi{10.1007/978-3-319-70566-8_29}

\end{thebibliography}
\end{document}